\documentclass[11pt,reqno]{amsart}

\usepackage[letterpaper,margin=1in]{geometry}
\usepackage{amsmath,amssymb,amsthm}
\usepackage{mathtools}
\usepackage{microtype}
\usepackage[hidelinks]{hyperref}

\hypersetup{
	pdftitle={Countable canonicity does not imply total canonicity},
	pdfsubject={Fine's question on canonicity in power}
}

\allowdisplaybreaks[1]

\theoremstyle{plain}
\newtheorem{theorem}{Theorem}[section]
\newtheorem{lemma}[theorem]{Lemma}
\newtheorem{proposition}[theorem]{Proposition}
\newtheorem{claim}[theorem]{Claim}

\numberwithin{equation}{section}
\newcommand{\doi}[2]{\href{https://doi.org/#1}{#2}}

\title[Countable canonicity and total canonicity]
{Countable canonicity does not imply total canonicity}

\author{Mitar Nedeljkovi\'c}
\address{University of Pristina in Kosovska Mitrovica, Serbia}
\email{mitar.nedeljkovic@pr.ac.rs}
\date{}

\begin{document}

\begin{abstract}
We resolve a question of Fine from 1975 by constructing a countably canonical normal modal logic that is not totally canonical. More precisely, we give an explicit recursively axiomatized normal monomodal logic \(L\) containing the McKinsey formula \(M=\Box\Diamond p\to\Diamond\Box p\) such that \(F_L^{\aleph_0}\models L\), whereas \(F_L^\kappa\not\models M\) for every \(\kappa\geq 2^{\aleph_0}\). The axioms express simultaneous choice principles for finite families of transversals of successor sets. In the countable language, topological compactness and a branch-selection lemma extend these principles from clopen to arbitrary transversals. In languages with at least continuum many variables, assigning a distinct variable to each infinite branch of a tree yields a diagonal valuation falsifying \(M\) at a canonical world.
\end{abstract}
\maketitle

\section{Introduction}

For a consistent normal modal logic \(L\) and a cardinal \(\kappa\), let \(F_L^\kappa\) denote the canonical frame of \(L\) in a language with \(\kappa\) propositional variables. The truth lemma ensures that every theorem of \(L\) in this language is true everywhere on \(F_L^\kappa\) under the canonical valuation. It does not, however, ensure validity under arbitrary valuations. Following Goldblatt and Hodkinson~\cite[p.~705]{GH24}, we say that \(L\) is \emph{canonical in power \(\kappa\)} if \(F_L^\kappa\models L\), and \emph{totally canonical} if it is canonical in every power. We call \(L\) \emph{countably canonical} if it is canonical in power \(\aleph_0\). In 1975 Fine asked whether a countably canonical logic could fail to be canonical in a larger power~\cite[p.~30]{Fine75} (see also~\cite[p.~711]{GH24}). We show that it can.

Although each formula contains only finitely many variables, the stock of variables used to construct the canonical frame determines its space of maximal consistent sets. Frame validity quantifies over arbitrary valuations on that space. The corresponding algebraic question is whether a variety of modal algebras can fail to be closed under canonical extensions even though it contains the canonical extension of every countable member~\cite[p.~293]{BRV} (see also~\cite[pp.~710--711]{GH24}).

Several substantial positive results are known. Fine's characterization of canonical transitive subframe logics~\cite[pp.~641--642]{Fine85} implies that countable canonicity entails total canonicity for this class; see also~\cite[p.~706]{GH24}. Zakharyaschev extended this analysis to transitive cofinal subframe logics~\cite[pp.~422, 434]{Zak}; see also~\cite[p.~706]{GH24}. Wolter subsequently removed the transitivity restriction for subframe logics~\cite[pp.~61--62]{Wolter}. Goldblatt constructed a variety that is canonical in every finite power but is not totally canonical~\cite[pp.~593, 599--601]{G95}. As Goldblatt and Hodkinson observe~\cite[p.~711]{GH24}, this example already fails canonicity in power \(\aleph_0\). More recently, Goldblatt and Hodkinson~\cite[p.~733]{GH24} proved that every countably canonical normal modal logic of finite achronal width is totally canonical. They left Fine's question open in full generality~\cite[pp.~733--734]{GH24}.

Our counterexample is a recursively axiomatized normal modal logic \(L\) that is canonical in power \(\aleph_0\) but fails canonicity in every power \(\kappa\geq\mathfrak c\), where \(\mathfrak c=2^{\aleph_0}\). The failure is witnessed by the McKinsey formula \(M=\Box\Diamond p\to\Diamond\Box p\), whose noncanonicity was established by Goldblatt~\cite[p.~561]{G91}. The logic \(L\) is generated over \(\mathsf K\) by a recursive sequence of axioms \(A_m\), each expressing a finite choice principle.

\begin{theorem}\label{thm:main}
	There exists a consistent recursively axiomatized normal modal logic \(L\) such that
	\[
	M\in L,\qquad F_L^{\aleph_0}\models L,\qquad
	F_L^\kappa\not\models M
	\quad\text{for every cardinal }\kappa\ge\mathfrak c.
	\]
\end{theorem}
Thus countable canonicity does not imply total canonicity.

For a world \(w\), write \(R(w)=\{y:wRy\}\) for its set of successors and \(R^2(w)=\bigcup_{y\in R(w)}R(y)\) for its set of two-step successors. Call a set \(U\) a \emph{transversal at \(w\)} if every successor of \(w\) has a successor in \(U\). Then \(M\) fails at \(w\) exactly when the truth set of \(p\) and its complement are both transversals at \(w\).

The axiom \(A_m\) requires a simultaneous choice of points in \(R^2(w)\) for \(m\) transversals. The choices are indexed by the nodes at depth \(m\) of the tree introduced in Section~\ref{sec:choice}. On the canonical frame over the countable language, the axioms first give these choices for clopen transversals. Topological compactness and a branch-selection argument then extend the choice principle to arbitrary transversals.

Let \(T\) be the set of infinite branches of the tree. In languages with at least continuum many variables, we assign a distinct variable \(q_a\) to each \(a\in T\). We construct a canonical world \(w\) such that every \(z\in R^2(w)\) codes a branch \(a(z)\). For each \(y\in R(w)\), there is a branch \(a\in T\) such that two points in \(R(y)\) code \(a\) but disagree on \(q_a\). The diagonal valuation \(V(p)=\{z\in R^2(w):q_{a(z)}\in z\}\) therefore falsifies \(M\) at \(w\).

\section{Canonical frames and the choice axioms}\label{sec:choice}

Following Fine~\cite[pp.~16--17]{Fine75}, we regard \(L\) as a normal modal logic in a fixed reference language with countably infinitely many propositional variables. For a formula \(\varphi\) in an arbitrary language, we write \(\varphi\in L\) if some, equivalently every, injective renaming of its finitely many variables into the reference language belongs to \(L\). The choice of renaming is immaterial because \(L\) is closed under uniform substitution. In \(F_L^\kappa\models L\), we test every formula of the reference logic \(L\) under arbitrary valuations on \(F_L^\kappa\), even when \(\kappa\) is finite.

A set \(\Delta\) of formulas is \(L\)-consistent if \(\neg\bigwedge\Delta_0\notin L\) for every finite \(\Delta_0\subseteq\Delta\), with \(\bigwedge\varnothing=\top\). We use Fine's canonical construction for arbitrary languages~\cite[p.~18]{Fine75}, together with the standard Lindenbaum, existence and truth lemmas~\cite[pp.~197--199]{BRV}.

For a cardinal \(\kappa\), let \(F_L^\kappa=(W,R)\) be the canonical frame of \(L\) in the language with \(\kappa\) propositional variables. Its worlds are the maximal \(L\)-consistent sets of formulas in this language, where maximality is with respect to inclusion. The canonical relation is given by \(uRv\) iff \(\{\varphi:\Box\varphi\in u\}\subseteq v\). We write \(R(u)=\{v\in W:uRv\}\) for the set of successors of \(u\).

For each formula \(\varphi\), put \(\widehat{\varphi}=\{u\in W:\varphi\in u\}\). Under the canonical valuation \(V_0(p)=\widehat p\), the truth lemma~\cite[p.~199]{BRV} gives \(u\models_{V_0}\varphi\) iff \(\varphi\in u\). Thus \(\widehat{\varphi}\) is the truth set of \(\varphi\) under the canonical valuation. We call subsets of \(W\) of this form \emph{definable}.

We shall use the standard topological characterization of canonical general frames. The canonical construction may be parametrized by an arbitrary set of propositional variables~\cite[p.~293]{BRV}; equipped with the definable sets as its admissible sets, the resulting canonical general frame is descriptive~\cite[pp.~304, 308]{BRV}. Consequently, the definable sets form a basis for a compact Hausdorff topology on \(W\), called the \emph{Stone topology}, and are precisely its clopen sets~\cite[p.~315]{BRV}. In particular, when \(\kappa=\aleph_0\), there are only countably many clopen subsets of \(W\), since there are only countably many formulas.

For each \(u\in W\), the successor set \(R(u)\) is closed in \(W\), hence compact, by the point-closedness of descriptive frames~\cite[p.~315]{BRV}. The relation \(R\) itself is closed in \(W\times W\), since \((W\times W)\setminus R=\bigcup_{\varphi}\widehat{\Box\varphi}\times\widehat{\neg\varphi}\).

We shall also use the fact that, for every clopen set \(U\subseteq W\), the set of worlds having a successor in \(U\) is itself clopen. Indeed, writing \(U=\widehat{\varphi}\), the canonical existence lemma~\cite[pp.~198--199]{BRV} gives
\[
\{u\in W:R(u)\cap\widehat{\varphi}\neq\varnothing\}=\widehat{\Diamond\varphi}.
\tag{\(\ast\)}\label{eq:diamond-clopen}
\]

Let \(w\) be a world in a Kripke frame \((W,R)\). We write \(R^2(w)=\bigcup_{y\in R(w)}R(y)\) for the set of worlds reachable from \(w\) by a two-step \(R\)-path. A set \(U\subseteq W\) is a \emph{transversal at \(w\)} if it meets the successor set of every successor of \(w\), that is, if \(U\cap R(y)\neq\varnothing\) for every \(y\in R(w)\). Whether \(U\) is a transversal at \(w\) depends only on its intersection with \(R^2(w)\).

The McKinsey formula \(M=\Box\Diamond p\to\Diamond\Box p\) is equivalent to \(\Diamond(\Box p\lor\Box\neg p)\), a formulation used by Goldblatt~\cite[pp.~556--557]{G91}. Its failure admits a convenient characterization in terms of transversals. Suppose that \(U\) is the truth set of \(p\). Then \(w\models\Box\Diamond p\) iff \(U\) is a transversal at \(w\), while \(w\models\Box\Diamond\neg p\) iff \(W\setminus U\) is a transversal at \(w\). Since \(\Box\Diamond\neg p\) is equivalent to \(\neg\Diamond\Box p\), we obtain
\[
w\not\models M
\quad\Longleftrightarrow\quad
U\ \text{and its complement are both transversals at }w.
\tag{\(\dagger\)}\label{eq:M-transversal}
\]

The axioms introduced below will express a simultaneous choice principle for finite families of transversals at \(w\). To formulate this principle, we shall index the chosen points of \(R^2(w)\) by the nodes at a fixed depth of a rapidly branching tree.

Consider a rooted tree in which every node at depth \(n-1\) has \(b_n=2^{n+2}\) children, numbered from \(0\) to \(b_n-1\), for \(n\geq1\). A node at depth \(d\) can thus be identified with the finite word recording the successive choices of children along the path from the root to that node, while an infinite branch is determined by an infinite sequence of such choices. Accordingly, let
\[
T_d=\prod_{1\leq n\leq d}\{0,\ldots,b_n-1\}\quad(d\geq1),
\qquad
T=\prod_{n\geq1}\{0,\ldots,b_n-1\},
\]
and put \(T_0=\{\varnothing\}\), where \(\varnothing\) denotes the empty word corresponding to the root. Thus \(T_d\) is the set of nodes at depth \(d\), and \(T\) is the set of infinite branches.

For a branch or finite word \(t\) of length at least \(d\), write \(t\upharpoonright d\) for its prefix of length \(d\). We say that \(t\) \emph{extends} \(s\in T_d\) if \(t\upharpoonright d=s\), and write \([s]=\{a\in T:a\upharpoonright d=s\}\) for the set of all branches extending \(s\).

A \emph{level-\(n\) satellite} of a branch \(a\in T\) is a branch that agrees with \(a\) on the first \(n-1\) coordinates and differs from it at coordinate \(n\). There is no restriction on the remaining coordinates. We use the same terminology for finite words of equal length \(d\) whenever \(1\leq n\leq d\).

A \emph{comb} in \(T\) consists of a branch \(a\), called the \emph{centre}, together with one level-\(n\) satellite \(a_n\) of \(a\) for each \(n\geq1\). Similarly, a \emph{comb} in \(T_d\) is a set that can be written as \(\{s,s_1,\ldots,s_d\}\), where \(s\in T_d\) is the centre and \(s_n\) is a level-\(n\) satellite of \(s\) for each \(1\leq n\leq d\). For example, \(\{(0,0),(1,0),(0,1)\}\) is a comb in \(T_2\) with centre \((0,0)\), level-\(1\) satellite \((1,0)\), and level-\(2\) satellite \((0,1)\); the same set can also be presented with \((0,1)\) as its centre. Thus the centre of a finite comb need not be unique. Whenever we write a comb in this form, we understand that a particular choice of centre and corresponding satellites has been fixed.

We shall repeatedly use the fact that projection preserves combs. More precisely, if \(C\) is a comb in \(T\), or in \(T_k\) with \(k\geq d\), then \(C\upharpoonright d=\{t\upharpoonright d:t\in C\}\) is a comb in \(T_d\) centred at the length-\(d\) prefix of the original centre. Indeed, the first \(d\) satellites retain their respective first differences from the centre under projection, while every later satellite agrees with the centre on its first \(d\) coordinates and hence projects to the centre.

\begin{lemma}[Branch lemma]\label{lem:branch}
	Let \(d\geq0\) and \(s\in T_d\). For each \(n>d\), let \(\ell_n:[s]\to\Lambda_n\) be a labelling of the branches extending \(s\), where \(|\Lambda_n|<b_n\). Then there exists a branch \(a\in[s]\) such that, for every \(n>d\), there is a level-\(n\) satellite \(a_n\) of \(a\) satisfying \(\ell_n(a_n)=\ell_n(a)\).
\end{lemma}

\begin{proof}
	We construct \(a\) recursively, extending \(s\) one coordinate at a time. Suppose that we have chosen a prefix \(u\in T_{n-1}\) extending \(s\), and consider the labelling \(\ell_n\) restricted to \([u]\). Call a child \(v\) of \(u\) \emph{forbidden} if some label occurs among the branches extending \(v\) but among no branches extending any other child of \(u\).
	
	Each label can forbid at most one child. Since \(u\) has \(b_n\) children and fewer than \(b_n\) labels are available, at least one child is not forbidden. Choose such a child as the next prefix of \(a\). By construction, every label occurring among the branches extending the chosen child also occurs among the branches extending some other child of \(u\).
	
	Continuing in this way determines a branch \(a\in[s]\). Fix \(n>d\). By the choice made at level \(n\), there is a branch \(a_n\) extending a different child of \(a\upharpoonright(n-1)\) such that \(\ell_n(a_n)=\ell_n(a)\). Thus \(a_n\) agrees with \(a\) on the first \(n-1\) coordinates and differs from it at coordinate \(n\), as required.
\end{proof}

Combs let us pass between finite and infinite choices. Projection takes an infinite comb to a finite one. To go in the other direction, we use the branch lemma to choose a representative branch above each word at a fixed depth. The representatives of any comb at that depth can then be completed to an infinite comb whose additional satellites match the centre's labels at their respective levels. Thus, if an additional satellite belongs to a set whose membership is recorded at its level, so does the centre. In Section~\ref{sec:countable} we shall record membership in up to \(n\) sets at level \(n\), so we take \(b_n>2^n\).

Fix \(m\geq1\) and let \(p_1,\ldots,p_m\) be distinct propositional variables. Suppose that their truth sets are transversals at a world \(w\). We wish to choose a point \(x_s\in R^2(w)\) for each \(s\in T_m\) in such a way that, for every comb \(C\) in \(T_m\), the set \(\{x_s:s\in C\}\) meets all \(m\) transversals.

To express this requirement in the modal language, let \(\mathcal H_m\) be the family of all subsets of \(T_m\) that meet every comb in \(T_m\). For each \(i\), we use a set \(H_i\in\mathcal H_m\) to specify the words \(s\) for which the chosen point \(x_s\) is required to satisfy \(p_i\). Thus, for each \(s\in T_m\), a single two-step successor must satisfy all the variables \(p_i\) for which \(s\in H_i\). Taking the disjunction over all possible choices of \(H_1,\ldots,H_m\), we obtain the axiom
\begin{equation}\label{eq:Am}
	A_m=
	\left(\bigwedge_{i=1}^m\Box\Diamond p_i\right)
	\longrightarrow
	\bigvee_{(H_1,\ldots,H_m)\in\mathcal H_m^m}
	\ \bigwedge_{s\in T_m}
	\Diamond^2\left(\bigwedge_{\{i:s\in H_i\}}p_i\right),
\end{equation}
where \(\Diamond^2\varphi\) abbreviates \(\Diamond\Diamond\varphi\) and the empty conjunction is interpreted as \(\top\).

Each \(A_m\) is a finite formula. Moreover, the sequence \((A_m)_{m\geq1}\) is recursive, since given \(m\) we can effectively enumerate the words in \(T_m\), the combs in \(T_m\), and hence the members of \(\mathcal H_m\).

\begin{lemma}\label{lem:choice}
	Let \(m\geq1\), let \(w\) be a world in a Kripke model, and let \(U_i\) be the truth set of \(p_i\) for \(1\leq i\leq m\). The antecedent of \(A_m\) holds at \(w\) if and only if each \(U_i\) is a transversal at \(w\). The consequent holds at \(w\) if and only if there are points \(x_s\in R^2(w)\), indexed by \(s\in T_m\) and not necessarily distinct, such that
	\begin{equation}\label{eq:finite-choice}
		\{x_s:s\in C\}\cap U_i\neq\varnothing
		\qquad
		\text{for every comb }C\subseteq T_m\text{ and every }1\leq i\leq m.
	\end{equation}
\end{lemma}

\begin{proof}
	The first assertion follows from the truth conditions for \(\Box\Diamond p_i\). For the second, suppose that the disjunct indexed by \((H_1,\ldots,H_m)\in\mathcal H_m^m\) holds at \(w\). For each \(s\in T_m\), choose a two-step successor \(x_s\) witnessing the corresponding \(\Diamond^2\)-conjunct. Thus \(x_s\in U_i\) whenever \(s\in H_i\). For every comb \(C\) and every \(i\), some \(s\in C\cap H_i\) exists, so \(x_s\) witnesses \eqref{eq:finite-choice}.
	
	Conversely, given such points, put \(H_i=\{s\in T_m:x_s\in U_i\}\). By \eqref{eq:finite-choice}, each \(H_i\) meets every comb and hence belongs to \(\mathcal H_m\). For each \(s\), the point \(x_s\) satisfies all \(p_i\) with \(s\in H_i\), so it witnesses the corresponding \(\Diamond^2\)-conjunct. Hence the chosen disjunct holds at \(w\).
\end{proof}

We next show that \(A_2\) and the McKinsey formula generate the same normal modal logic. Our colouring argument is analogous to Goldblatt's use of binary subtrees whose leaves all have the same colour~\cite[pp.~560--561]{G91}.

\begin{proposition}\label{prop:M}
	The normal modal logics generated by \(A_2\) and by \(M\) coincide.
\end{proposition}

\begin{proof}
	We first show that every two-colouring of \(T_2\) admits a monochromatic comb. Let \(c:T_2\to\{0,1\}\) be such a colouring. For every \(n\geq1\), label each branch \(a\in T\) by \(\ell_n(a)=c(a\upharpoonright2)\). Since \(2<b_n\) for every \(n\geq1\), we may apply Lemma~\ref{lem:branch} with \(s=\varnothing\). The resulting branch \(a\) and its first two satellites \(a_1,a_2\) satisfy
	\[
	c(a\upharpoonright2)=c(a_1\upharpoonright2)=c(a_2\upharpoonright2).
	\]
	Their projections to depth \(2\) therefore form a monochromatic comb in \(T_2\).
	
	It follows that any two members of \(\mathcal H_2\) intersect. Indeed, let \(H_1,H_2\in\mathcal H_2\), and colour the words in \(H_1\) red and those in \(T_2\setminus H_1\) blue. By the preceding argument, there is a monochromatic comb \(C\). Since \(H_1\) meets every comb, \(C\) must be red, so \(C\subseteq H_1\). Since \(H_2\) also meets every comb, we have \(C\cap H_2\neq\varnothing\), and hence \(H_1\cap H_2\neq\varnothing\).
	
	Now substitute \(p_1:=p\) and \(p_2:=\neg p\) in \(A_2\). Consider any disjunct of the resulting consequent, indexed by \((H_1,H_2)\in\mathcal H_2^2\). Choosing \(s\in H_1\cap H_2\), we see that this disjunct contains the conjunct \(\Diamond^2(p\land\neg p)\). Its negation is a theorem of \(\mathsf K\), by applying necessitation twice to the tautology \(\neg(p\land\neg p)\) and using modal duality. Thus every disjunct, and hence the entire consequent, is refutable in \(\mathsf K\).
	
	The substituted instance of \(A_2\) therefore yields \(\neg(\Box\Diamond p\land\Box\Diamond\neg p)\). By propositional reasoning and modal duality, this is equivalent to \(\Box\Diamond p\to\Diamond\Box p\).

	Conversely, work in \(\mathsf K+M\). The antecedent of \(A_2\) implies \(\Diamond\Box p_1\land\Box\Diamond p_2\) by \(M\). The theorem \((\Diamond\varphi\land\Box\psi)\to\Diamond(\varphi\land\psi)\) of \(\mathsf K\) gives \(\Diamond(\Box p_1\land\Diamond p_2)\). Applying the same implication inside the diamond by monotonicity yields \(\Diamond^2(p_1\land p_2)\). This implies the disjunct with \(H_1=H_2=T_2\), proving \(A_2\).
\end{proof}

Henceforth, let \(L\) be the least normal modal logic containing \(A_m\) for every \(m\geq1\). Since the sequence \((A_m)_{m\geq1}\) is recursive, \(L\) is recursively axiomatized. To see that \(L\) is consistent, consider the one-point reflexive frame. Every transversal at its unique world contains that world, so choosing it for every \(s\in T_m\) satisfies \eqref{eq:finite-choice}. By Lemma~\ref{lem:choice}, this frame validates every \(A_m\), and hence validates \(L\). Finally, Proposition~\ref{prop:M} gives \(M\in L\).

Already \(A_3\) lies outside \(\mathsf K+M\). Consider Goldblatt's trellis~\cite[p.~557]{G91}, with three reflexive leaves \(x_1,x_2,x_3\), each seeing only itself. The root sees precisely three midpoints, one for each pair of leaves, and each midpoint sees precisely its pair. The frame validates \(M\), since every two-colouring of the leaves has a monochromatic pair and every nonroot world has a successor that sees only itself. At the root, the sets \(U_i=\{x_j:1\leq j\leq3,\ j\neq i\}\) are transversals. Any assignment of a two-step successor to each word in \(T_3\) colours \(T_3\) by the three leaves. Applying Lemma~\ref{lem:branch} at the empty word with this colouring pulled back to \(T\) at every level gives a monochromatic comb in \(T_3\), since \(3<b_n\) for all \(n\). If its colour is \(x_i\), its image misses \(U_i\). By Lemma~\ref{lem:choice}, \(A_3\) therefore fails at the root when \(p_i\) is interpreted by \(U_i\).

\section{Canonicity in the countable language}\label{sec:countable}

We now prove that \(L\) is canonical in power \(\aleph_0\). The canonical construction ensures that the choice principle expressed by each \(A_m\) holds for clopen transversals. Our task is to extend this principle to arbitrary transversals. The crucial fact that makes this possible is that \(F_L^{\aleph_0}\) has only countably many clopen subsets.

\begin{theorem}\label{thm:countable}
	The frame \(F_L^{\aleph_0}\) validates every \(A_m\), and hence \(F_L^{\aleph_0}\models L\).
\end{theorem}

\begin{proof}
	Write \(F_L^{\aleph_0}=(W,R)\). Recall that the canonical general frame of \(L\) validates \(L\) under every admissible valuation~\cite[p.~306]{BRV}. Since its admissible sets are precisely the clopen subsets of \(W\), every \(A_m\) holds at every world under every clopen valuation.

	In particular, the frame is serial. Indeed, at a world with no successors the antecedent of \(A_1\) would be vacuously true, whereas every \(\Diamond^2\)-conjunct in its consequent would be false.
	
	Fix \(w\in W\) and put \(X=R^2(w)\). By seriality, \(X\neq\varnothing\), and \(W\) itself is a clopen transversal at \(w\). Since the canonical general frame is descriptive, \(R^2(w)\) is closed in \(W\)~\cite[pp.~315--316]{BRV}, and hence \(X\) is compact.

	Enumerate the clopen subsets of \(W\) as \(P_1,P_2,\ldots\), and the clopen transversals at \(w\) as \(U_1,U_2,\ldots\), repeating terms if necessary. Both enumerations are possible because the language is countable.
	
	By Lemma~\ref{lem:choice}, for each \(m\) we can choose points of \(X\) indexed by \(T_m\) so that the points selected on every comb in \(T_m\) meet \(U_1,\ldots,U_m\). Our first step is to obtain a single choice of points, indexed by the infinite branches of the tree, that works simultaneously for all clopen transversals.
	
	\begin{claim}\label{clm:g}
		There exists a map \(g:T\to X\) such that, for every comb \(C\) in \(T\), the image \(g[C]\) meets every clopen transversal at \(w\).
	\end{claim}
	
	\begin{proof}
		We shall first choose a point \(x_s\in X\) for every nonempty finite word \(s\). For each branch \(a\in T\), we shall then define \(g(a)\) to be a cluster point of the sequence \((x_{a\upharpoonright d})_{d\geq1}\). The difficulty is that the sequences associated with different branches of a comb need not approach their respective cluster points at the same depths. We therefore impose conditions that allow the prefixes of the satellites to be chosen independently of one another and at greater depths than the prefix of the centre.

		Let \(d\geq1\) and let \(\{s,s_1,\ldots,s_d\}\) be a comb in \(T_d\) with centre \(s\). For each \(1\leq j\leq d\), let \(t_j\) be any finite extension of \(s_j\), possibly \(s_j\) itself. For every such choice, we require
		\begin{equation}\label{eq:mixed}
			\{x_s,x_{t_1},\ldots,x_{t_d}\}\cap U_i\neq\varnothing
			\qquad(1\leq i\leq d).
		\end{equation}
		
		Put \(I=\bigcup_{d\geq1}T_d\). The space of all assignments \((x_s)_{s\in I}\) is the product \(X^I\). Each factor \(X\) is a Boolean space, being a closed subspace of the compact Hausdorff space \(W\) with its clopen basis. Hence \(X^I\) is compact by Tychonoff's theorem (see also~\cite[pp.~119--120]{Halmos} on products of Boolean spaces). For each fixed \(i\), the condition in \eqref{eq:mixed} defines a closed subset of \(X^I\), since it is a finite union of inverse images of the closed set \(U_i\cap X\) under coordinate projections. It therefore suffices to show that every finite collection of these requirements can be satisfied simultaneously.
		
		Fix a finite collection of requirements and choose \(N\geq1\) at least as large as the length of every word occurring in them. In particular, only the transversals \(U_1,\ldots,U_N\) can occur in these requirements. Since \(A_N\) holds at \(w\) under the clopen valuation \(p_i\mapsto U_i\), Lemma~\ref{lem:choice} gives points \(z_r\in X\), indexed by \(r\in T_N\), such that the points selected on every comb in \(T_N\) meet each of \(U_1,\ldots,U_N\).

		Define \(h:T\to X\) by \(h(a)=z_{a\upharpoonright N}\). Since the projection of any infinite comb to depth \(N\) is a comb in \(T_N\), the image under \(h\) of every infinite comb meets each of \(U_1,\ldots,U_N\).
		
		We now use the branch lemma to choose the coordinates \(x_s\). For each \(s\in T_d\) with \(1\leq d\leq N\), label every branch \(t\in[s]\) by the vector
		\[
		\bigl(1_{U_1}(h(t)),\ldots,1_{U_d}(h(t))\bigr),
		\]
		where \(1_U\) denotes the indicator function of \(U\). Use this same labelling at every level \(n>d\). Since there are at most \(2^d<b_n\) labels, Lemma~\ref{lem:branch} supplies a branch \(a_s\in[s]\) having a satellite with the same label at every level \(n>d\). Fix one such branch for each \(s\) and put \(x_s=h(a_s)\). Assign arbitrary values in \(X\) to the remaining coordinates.
		
		To verify that these choices satisfy the entire finite collection, consider any one of its requirements \eqref{eq:mixed}. Since \(a_s\) extends \(s\) and \(a_{t_j}\) extends \(s_j\), their first difference occurs at coordinate \(j\). Thus \(a_{t_j}\) is a level-\(j\) satellite of \(a_s\) for each \(1\leq j\leq d\). Complete these branches to an infinite comb \(C\) with centre \(a_s\) by taking, at every level \(n>d\), a satellite of \(a_s\) with the same label as \(a_s\).

		Fix \(1\leq i\leq d\). Since \(d\leq N\), we have \(h[C]\cap U_i\neq\varnothing\). If this intersection is witnessed by an added satellite \(t\), then \(h(t)\in U_i\) implies \(h(a_s)\in U_i\), by equality of their labels. In either case, at least one of \(h(a_s),h(a_{t_1}),\ldots,h(a_{t_d})\) belongs to \(U_i\). By the definition of the coordinates \(x_s\), this is precisely the required intersection in \eqref{eq:mixed}.
		
		We have therefore satisfied all the requirements in the chosen finite collection simultaneously. By compactness of \(X^I\), there exists an array \((x_s)_{s\in I}\) satisfying every instance of \eqref{eq:mixed}.
		
		We can now define \(g\). For each \(a\in T\), choose a cluster point of the sequence \((x_{a\upharpoonright d})_{d\geq1}\), that is, choose
		\[
		g(a)\in\bigcap_{k\geq1}\overline{\{x_{a\upharpoonright d}:d\geq k\}}^{\,X}.
		\]
		Such a point exists because the sets in this intersection are nested nonempty closed subsets of the compact space \(X\). In particular, every neighbourhood of \(g(a)\) contains terms \(x_{a\upharpoonright d}\) with arbitrarily large \(d\).
		
		Let \(C=\{a,a_1,a_2,\ldots\}\) be an infinite comb with centre \(a\), and suppose, towards a contradiction, that \(g[C]\cap U_i=\varnothing\) for some \(i\). Since \(X\setminus U_i\) is an open neighbourhood of \(g(a)\) in \(X\), we may choose \(d\geq i\) such that \(x_{a\upharpoonright d}\notin U_i\). For each \(1\leq j\leq d\), the same argument applied to \(g(a_j)\) gives a prefix \(t_j\) of \(a_j\), of length at least \(d\), such that \(x_{t_j}\notin U_i\). The lengths of these prefixes need not coincide.
		
		Now \(\{a\upharpoonright d,a_1\upharpoonright d,\ldots,a_d\upharpoonright d\}\) is a comb in \(T_d\) with centre \(a\upharpoonright d\), and each \(t_j\) extends its level-\(j\) satellite. Since \(i\leq d\), condition \eqref{eq:mixed} requires at least one of \(x_{a\upharpoonright d},x_{t_1},\ldots,x_{t_d}\) to belong to \(U_i\), contradicting our choices. This proves the claim.
	\end{proof}
	
	Claim~\ref{clm:g} ensures that the image of every comb meets every clopen transversal at \(w\). We now show that whenever the image is closed, it meets every transversal at \(w\), whether clopen or not.

	Let \(C\subseteq T\) be a comb and suppose that \(K=g[C]\) is closed in \(W\). We claim that \(K\) contains the entire successor set \(R(y)\) of some \(y\in R(w)\). Suppose otherwise. For each \(y\in R(w)\), choose \(z_y\in R(y)\setminus K\). Since \(W\setminus K\) is open and the clopen sets form a basis, there is a clopen set \(B_y\) with \(z_y\in B_y\subseteq W\setminus K\).
	
	For each \(y\in R(w)\), put \(O_y=\{u\in W:R(u)\cap B_y\neq\varnothing\}\). By \eqref{eq:diamond-clopen}, each \(O_y\) is clopen. Moreover, \(y\in O_y\), since \(z_y\in R(y)\cap B_y\). Thus the sets \(O_y\) form an open cover of \(R(w)\). By compactness, finitely many of them, say \(O_{y_1},\ldots,O_{y_k}\), cover \(R(w)\). It follows that \(B=B_{y_1}\cup\cdots\cup B_{y_k}\) meets \(R(u)\) for every \(u\in R(w)\). Hence \(B\) is a clopen transversal at \(w\) disjoint from \(K\), contradicting Claim~\ref{clm:g}.
	
	We conclude that \(R(y)\subseteq K\) for some \(y\in R(w)\). Since every transversal at \(w\) meets \(R(y)\), every such transversal meets \(K\).
	
	Fix \(m\geq1\) and let \(V_1,\ldots,V_m\) be arbitrary transversals at \(w\). To apply the preceding observation, we shall construct combs whose images under \(g\) are closed. For this purpose, we use labels that record both membership in the given transversals and membership in an increasing number of clopen sets. The former will allow us to discard the additional satellites, while the latter will ensure convergence of their images to the image of the centre.

	Fix \(s\in T_m\). For each \(n>m\), label every branch \(t\in[s]\) by
	\[
	\ell_n(t)=\bigl(1_{V_1}(g(t)),\ldots,1_{V_m}(g(t)),1_{P_1}(g(t)),\ldots,1_{P_{n-m}}(g(t))\bigr).
	\]
	Each label consists of \(n\) bits, so there are at most \(2^n<b_n\) possible labels. By Lemma~\ref{lem:branch}, there is a branch \(a_s\in[s]\) having, for every \(n>m\), a level-\(n\) satellite \(t_{s,n}\) satisfying \(\ell_n(t_{s,n})=\ell_n(a_s)\).
	
	Equality of the first \(m\) entries gives \(g(t_{s,n})\in V_i\) if and only if \(g(a_s)\in V_i\), for every \(1\leq i\leq m\). Equality of the remaining entries gives
	\begin{equation}\label{eq:conv}
		g(t_{s,n})\longrightarrow g(a_s)\qquad\text{as }n\to\infty.
	\end{equation}
	Indeed, let \(O\) be any neighbourhood of \(g(a_s)\). Since the clopen sets form a basis, there is a \(P_j\) with \(g(a_s)\in P_j\subseteq O\). For every \(n\geq m+j\), the label \(\ell_n\) records membership in \(P_j\), so \(g(t_{s,n})\in P_j\subseteq O\).
	
	Make these choices for every \(s\in T_m\) and put \(u_s=g(a_s)\). We claim that the resulting family satisfies \eqref{eq:finite-choice} for \(V_1,\ldots,V_m\). To see this, let \(\{s,s_1,\ldots,s_m\}\) be any comb in \(T_m\) with centre \(s\). Since \(a_s\) extends \(s\) and each \(a_{s_j}\) extends \(s_j\), the branch \(a_{s_j}\) is a level-\(j\) satellite of \(a_s\). Hence
	\[
	C=\{a_s,a_{s_1},\ldots,a_{s_m}\}\cup\{t_{s,n}:n>m\}
	\]
	is an infinite comb with centre \(a_s\).
	
	By \eqref{eq:conv}, the image \(g[C]\) consists of a convergent sequence together with its limit and finitely many additional points. It is therefore compact and, since \(W\) is Hausdorff, closed in \(W\). By the preceding observation, \(g[C]\) meets every \(V_i\). Moreover, if \(g(t_{s,n})\in V_i\) for some \(n>m\), then equality of the corresponding labels gives \(g(a_s)\in V_i\). Thus \(\{u_s,u_{s_1},\ldots,u_{s_m}\}\) already meets every \(V_i\), proving \eqref{eq:finite-choice}.
	
	We have shown that every family of \(m\) transversals at \(w\) admits a choice of points satisfying \eqref{eq:finite-choice}. By Lemma~\ref{lem:choice}, this is precisely what is required for \(A_m\) to hold at \(w\) under every valuation. Since \(w\) and \(m\) were arbitrary, \(F_L^{\aleph_0}\) validates every \(A_m\), and hence validates \(L\)~\cite[pp.~192--193]{BRV}.
\end{proof}

\section{Failure in larger powers}\label{sec:large}

	We now show that \(F_L^\kappa\) fails to validate \(M\) whenever \(\kappa\geq\mathfrak c\). Our first step is to construct a family of finite frames validating \(L\). These frames will be used to establish the finite satisfiability of a collection of formulas that we shall subsequently impose at a single canonical world.
	
	Our construction is closely related to the trellis-like frames used by Goldblatt~\cite[pp.~559--561]{G91} in his proof of the noncanonicity of the McKinsey axiom. In Goldblatt's construction the middle points correspond to binary subtrees of a finite ternary tree. In ours they correspond to combs at a fixed depth of the tree introduced in Section~\ref{sec:choice}.
	
	For \(k\geq1\), let \(G_k\) be the finite frame consisting of a root \(r\), one midpoint \(m_C\) for each comb \(C\subseteq T_k\), and one leaf \(x_t\) for each \(t\in T_k\). The root sees every midpoint, each midpoint sees precisely the leaves corresponding to the words in its comb, and each leaf sees only itself. Thus
	\[
	R(r)=\{m_C:C\text{ is a comb in }T_k\},\qquad R(m_C)=\{x_t:t\in C\},\qquad R(x_t)=\{x_t\}.
	\]

\begin{lemma}\label{lem:Gk}
	Every frame \(G_k\) validates every \(A_m\).
\end{lemma}

\begin{proof}
	Fix \(k,m\geq1\). By Lemma~\ref{lem:choice}, it suffices to show that at every world of \(G_k\), any family of \(m\) transversals admits a choice of points satisfying \eqref{eq:finite-choice}.
	
	First let \(u\neq r\). Whether \(u\) is a midpoint or a leaf, every successor \(v\) of \(u\) is a leaf and hence satisfies \(R(v)=\{v\}\). Consequently, every transversal at \(u\) contains every point of \(R^2(u)=R(u)\). Choosing any one of these points for all \(s\in T_m\) therefore satisfies \eqref{eq:finite-choice}.
	
	Now consider the root \(r\). Since every word in \(T_k\) can occur as the centre of a comb, \(R^2(r)=\{x_t:t\in T_k\}\). Define \(h:T\to R^2(r)\) by \(h(a)=x_{a\upharpoonright k}\). For every infinite comb \(B\), its projection \(C=B\upharpoonright k\) is a comb in \(T_k\), and \(h[B]=\{x_t:t\in C\}=R(m_C)\). Thus the image under \(h\) of every infinite comb meets every transversal at \(r\).
	
	Let \(U_1,\ldots,U_m\) be arbitrary transversals at \(r\). For each \(s\in T_m\), label every branch \(t\in[s]\) by
	\[
	\bigl(1_{U_1}(h(t)),\ldots,1_{U_m}(h(t))\bigr),
	\]
	using the same labelling at every level \(n>m\). Since there are at most \(2^m<b_n\) labels, Lemma~\ref{lem:branch} supplies a branch \(a_s\in[s]\) having a satellite with the same label at every level \(n>m\). Put \(u_s=h(a_s)\).
	
	Let \(\{s,s_1,\ldots,s_m\}\) be any comb in \(T_m\) with centre \(s\). The branches \(a_{s_1},\ldots,a_{s_m}\) are level-\(1\) through level-\(m\) satellites of \(a_s\), respectively. Complete them to an infinite comb \(B\) with centre \(a_s\) by choosing, at each level \(n>m\), a satellite with the same label as \(a_s\).
	
	As observed above, \(h[B]\) meets every \(U_i\). If an added satellite \(t\) satisfies \(h(t)\in U_i\), then equality of labels gives \(h(a_s)\in U_i\). Hence \(\{u_s,u_{s_1},\ldots,u_{s_m}\}\) meets every \(U_i\), establishing \eqref{eq:finite-choice}. This argument applies regardless of the relative sizes of \(k\) and \(m\), since the projection of \(B\) to depth \(k\) is always a comb in \(T_k\).
\end{proof}

The frames \(G_k\) show directly why the finite achronal width result of Goldblatt and Hodkinson does not apply to \(L\). A set of worlds is \emph{achronal} if their successor sets are pairwise incomparable under inclusion. For a logic of finite achronal width, the sizes of achronal subsets of \(R(u)\) are uniformly bounded over all worlds \(u\) in all frames validating the logic~\cite[pp.~720--722]{GH24}. In \(G_k\), distinct midpoints have distinct successor sets of size \(k+1\), so \(R(r)\) is achronal. Fixing a centre and its first \(k-1\) satellites and varying the last satellite gives at least \(b_k-1\) distinct combs. Since every \(G_k\) validates \(L\) by Lemma~\ref{lem:Gk}, no such bound exists for \(L\).

Fix a cardinal \(\kappa\geq\mathfrak c\). Since \(T\) is a countable product of nontrivial finite sets, it has cardinality \(2^{\aleph_0}=\mathfrak c\), whereas the set of finite words is countable. We may therefore choose pairwise distinct propositional variables \(p\), \(p_s\) for each nonempty finite word \(s\), and \(q_a\) for each branch \(a\in T\).

We shall impose a collection of requirements at a single world \(w\). The variables \(p_s\) will be used to associate a unique branch of \(T\) with each two-step successor of \(w\), while the variables \(q_a\) will allow us to distinguish points associated with the same branch. The variable \(p\) is reserved for the valuation that will ultimately falsify \(M\).

First, we require that at every two-step successor of \(w\), exactly one variable \(p_s\) with \(s\in T_d\) is true at each depth \(d\geq1\). Writing \(\Box^2\varphi\) for \(\Box\Box\varphi\), we impose, for every \(d\geq1\),
\begin{equation}\label{eq:unique}
	\Box^2\left(
	\bigvee_{s\in T_d}
	\left(p_s\land
	\bigwedge_{\substack{t\in T_d\\t\neq s}}\neg p_t\right)
	\right),
\end{equation}
where the words selected at different depths must also be coherent under truncation. To ensure this, whenever \(s\) and \(t\) are nonempty finite words with \(s\) a prefix of \(t\), we impose
\begin{equation}\label{eq:coherence}
	\Box^2(p_t\to p_s).
\end{equation}
Together, \eqref{eq:unique} and \eqref{eq:coherence} ensure that the words selected at any given two-step successor of \(w\) are precisely the nonempty prefixes of a unique branch of \(T\).

Next, we require that for every successor \(y\) of \(w\) and every depth \(d\geq1\), the words of length \(d\) realised among the successors of \(y\) include a comb in \(T_d\). The comb may depend on both \(y\) and \(d\). Accordingly, for every \(d\geq1\), we impose
\begin{equation}\label{eq:comb-realized}
	\Box\left(
	\bigvee_{C\text{ a comb in }T_d}
	\ \bigwedge_{s\in C}\Diamond p_s
	\right).
\end{equation}
Finally, fix a branch \(a\in T\). At any two-step successor of \(w\) coding a branch different from \(a\), we prescribe the truth value of \(q_a\) according to the parity of the first coordinate at which the two branches differ. Thus, whenever a finite word \(s\) first differs from \(a\) at coordinate \(n\), we impose
\begin{equation}\label{eq:parity}
	\Box^2(p_s\to q_a)\quad\text{if \(n\) is even},
	\qquad
	\Box^2(p_s\to\neg q_a)\quad\text{if \(n\) is odd}.
\end{equation}
At a point coding \(a\) itself, none of the parity implications for \(q_a\) has a true antecedent. For each successor \(y\) of \(w\), we shall find a branch \(a\), possibly depending on \(y\), such that for every \(n\geq1\) some code realised in \(R(y)\) first differs from \(a\) at coordinate \(n\). Compactness will then yield two points in \(R(y)\) coding \(a\) but disagreeing on \(q_a\).

Let \(\Gamma\) be the set of all instances of \eqref{eq:unique}--\eqref{eq:parity}, with \(a\) ranging over all branches of \(T\) in \eqref{eq:parity}.

\begin{lemma}\label{lem:Gamma}
	Every finite subset of \(\Gamma\) is satisfiable at the root of some \(G_k\). Consequently, \(\Gamma\) is \(L\)-consistent.
\end{lemma}

\begin{proof}
	Let \(\Gamma_0\subseteq\Gamma\) be finite. Choose \(k\geq1\) sufficiently large that every variable \(p_s\) occurring in \(\Gamma_0\) is indexed by a word of length at most \(k\). We shall define a valuation on \(G_k\) under which every member of \(\Gamma_0\) holds at the root \(r\).
	
	At each leaf \(x_t\), where \(t\in T_k\), make \(p_s\) true exactly when \(s\) is a nonempty prefix of \(t\). For every \(1\leq d\leq k\), the unique word of length \(d\) selected at \(x_t\) is therefore \(t\upharpoonright d\). Since these words are coherent under truncation and the two-step successors of \(r\) are precisely the leaves, every instance of \eqref{eq:unique} and \eqref{eq:coherence} in \(\Gamma_0\) holds at \(r\).
	
	To verify \eqref{eq:comb-realized}, fix \(1\leq d\leq k\) and consider any midpoint \(m_C\). The projection \(C\upharpoonright d\) is a comb in \(T_d\). For each \(s\in C\upharpoonright d\), there is some \(t\in C\) with \(t\upharpoonright d=s\). The corresponding leaf \(x_t\) is a successor of \(m_C\) satisfying \(p_s\). Thus \(m_C\) satisfies the disjunct indexed by \(C\upharpoonright d\). Since \(m_C\) was arbitrary, the root satisfies \eqref{eq:comb-realized} at depth \(d\).
	
	It remains to satisfy the parity requirements. For each \(q_a\) occurring in \(\Gamma_0\) and each leaf \(x_t\), make \(q_a\) true if the first coordinate at which \(t\) differs from \(a\) is even, and false if it is odd. If \(t=a\upharpoonright k\), assign either truth value, since no prefix of \(t\) differs from \(a\).
	
	To see that this assignment satisfies all the required instances of \eqref{eq:parity}, suppose that \(p_s\) is true at \(x_t\) and that \(s\) first differs from \(a\) at coordinate \(n\). Since \(s\) is a prefix of \(t\), the first difference between \(t\) and \(a\) also occurs at coordinate \(n\). Thus every parity requirement for \(q_a\) whose antecedent holds at \(x_t\) prescribes the same truth value, namely the one assigned above. All remaining atomic values may be assigned arbitrarily.
	
	We have shown that every member of \(\Gamma_0\) holds at the root of \(G_k\). By Lemma~\ref{lem:Gk}, \(G_k\) validates \(L\), so \(\neg\bigwedge\Gamma_0\notin L\). Since \(\Gamma_0\) was an arbitrary finite subset of \(\Gamma\), it follows that \(\Gamma\) is \(L\)-consistent.
\end{proof}

\begin{proposition}\label{prop:large}
	For every cardinal \(\kappa\geq\mathfrak c\),
	\[
	F_L^\kappa\not\models M.
	\]
\end{proposition}

\begin{proof}
	Fix \(\kappa\geq\mathfrak c\) and write \(F_L^\kappa=(W,R)\). By Lemma~\ref{lem:Gamma}, \(\Gamma\) is \(L\)-consistent, so the closure of \(L\cup\Gamma\) under modus ponens is a consistent \(L\)-theory. By Lindenbaum's lemma~\cite[p.~18]{Fine75}, this theory extends to a maximal \(L\)-consistent set \(w\in W\). By the truth lemma, every member of \(\Gamma\) is true at \(w\) under the canonical valuation \(V_0\).
	
	If \(z\in R^2(w)\), then \eqref{eq:unique} chooses exactly one word \(s_d\in T_d\) with \(p_{s_d}\in z\) at each depth \(d\), while \eqref{eq:coherence} gives \(s_d=s_{d+1}\upharpoonright d\). Hence these words are the prefixes of a unique branch \(a(z)\in T\), and for every \(d\geq1\) and every \(s\in T_d\),
	\[
	p_s\in z\quad\Longleftrightarrow\quad a(z)\upharpoonright d=s.
	\]
	
	We now define a valuation \(V\) that agrees with \(V_0\) on every variable except \(p\). At each two-step successor \(z\) of \(w\), we assign to \(p\) the truth value of the variable indexed by the branch coded by \(z\). More precisely, put
	\begin{equation}\label{eq:D}
		V(p)=D=\{z\in R^2(w):q_{a(z)}\in z\}.
	\end{equation}
	Since \(p\) does not occur in \(\Gamma\), every member of \(\Gamma\) remains true at \(w\) under \(V\).
	
	By \eqref{eq:M-transversal}, it suffices to show that both \(D\) and \(W\setminus D\) are transversals at \(w\). To this end, we shall show that every successor \(y\) of \(w\) has two successors coding the same branch \(a\) but disagreeing on the truth value of \(q_a\).
	
	Fix \(y\in R(w)\). We shall first find a branch \(a\in T\) such that, at every depth \(d\geq1\), the prefix \(a\upharpoonright d\) is the centre of a comb realised among the successors of \(y\).

	Call a comb \(C\subseteq T_d\) \emph{realised in \(R(y)\)} if, for every \(t\in C\), there exists \(z\in R(y)\) with \(a(z)\upharpoonright d=t\). Let \(S_d\subseteq T_d\) be the set of all possible centres of such combs. By \eqref{eq:comb-realized}, \(S_d\) is nonempty for every \(d\geq1\). Moreover, projecting a realised comb to a smaller depth again yields a realised comb. In particular, if \(s\in S_{d+1}\), then \(s\upharpoonright d\in S_d\).
	
	For each \(d\geq1\), put
	\[
	K_d=\{z\in R(y):a(z)\upharpoonright d\in S_d\}
	=R(y)\cap\bigcup_{s\in S_d}\widehat{p_s}.
	\]
	Each \(K_d\) is nonempty, since the centre of a realised comb is itself realised. Moreover, \(K_d\) is closed in \(R(y)\), since \(S_d\) is finite and every \(\widehat{p_s}\) is clopen. The projection property gives \(K_{d+1}\subseteq K_d\). By compactness of \(R(y)\), choose \(z^*\in\bigcap_{d\geq1}K_d\) and put \(a=a(z^*)\). Then \(a\upharpoonright d\in S_d\) for every \(d\geq1\), as required.
	
	For each \(n\geq1\), choose a realised comb in \(T_n\) centred at \(a\upharpoonright n\), and let \(s_n\) be its level-\(n\) satellite. Choose \(z_n\in R(y)\) with \(a(z_n)\upharpoonright n=s_n\). The branch \(a(z_n)\) first differs from \(a\) at coordinate \(n\). Since \(p_{s_n}\in z_n\), the corresponding instance of \eqref{eq:parity} gives
	\begin{equation}\label{eq:qparity}
		q_a\in z_n\quad\Longleftrightarrow\quad n\text{ is even}.
	\end{equation}
	
	Notice that \eqref{eq:qparity} concerns the fixed variable \(q_a\), whereas membership of \(z_n\) in \(D\) depends on \(q_{a(z_n)}\). Since \(a(z_n)\neq a\), we cannot yet conclude that \(D\) and its complement both meet \(R(y)\). We use compactness once more to obtain two points coding \(a\) itself.
	
	For each \(d\geq1\), put \(B_d=R(y)\cap\widehat{p_{a\upharpoonright d}}\). Thus \(B_d\) consists of the successors of \(y\) whose codes agree with \(a\) on the first \(d\) coordinates. Since \(z_n\in B_d\) whenever \(n>d\), equation~\eqref{eq:qparity} ensures that \(B_d\) meets both \(\widehat{q_a}\) and \(\widehat{\neg q_a}\).
	
	The sets \(B_d\) are closed in \(R(y)\) and satisfy \(B_{d+1}\subseteq B_d\). Consequently, both \((B_d\cap\widehat{q_a})_{d\geq1}\) and \((B_d\cap\widehat{\neg q_a})_{d\geq1}\) are decreasing families of nonempty closed subsets of \(R(y)\). By compactness, choose
	\[
	z^0\in\bigcap_{d\geq1}(B_d\cap\widehat{q_a}),
	\qquad
	z^1\in\bigcap_{d\geq1}(B_d\cap\widehat{\neg q_a}).
	\]
	Both points belong to every \(B_d\), so their codes agree with \(a\) at every depth. Hence \(a(z^0)=a(z^1)=a\), while \(q_a\in z^0\) and \(q_a\notin z^1\). By \eqref{eq:D}, it follows that \(z^0\in D\) and \(z^1\notin D\).
	
	Thus both \(D\) and \(W\setminus D\) meet \(R(y)\). Since \(y\in R(w)\) was arbitrary, both are transversals at \(w\). By \eqref{eq:M-transversal}, we obtain \(w\not\models_V M\), and therefore \(F_L^\kappa\not\models M\).
\end{proof}

Proposition~\ref{prop:M}, Theorem~\ref{thm:countable}, and Proposition~\ref{prop:large} together prove Theorem~\ref{thm:main}.

\section{Conclusion}

The logic \(L\) constructed here is countably canonical, yet the one-variable formula \(M\in L\) fails on \(F_L^\kappa\) for every \(\kappa\geq\mathfrak c\). The additional variables allow us to specify a canonical world \(w\) at which the truth set of \(p\) can be chosen to meet every \(R(y)\), \(y\in R(w)\), while its complement does the same.

Let \(\lambda\) be the least cardinal at which \(L\) fails to be canonical. Since canonicity in any power implies canonicity in every smaller power~\cite[p.~705]{GH24}, Theorem~\ref{thm:main} gives \(\aleph_1\leq\lambda\leq\mathfrak c\). Under the continuum hypothesis these bounds coincide. If \(\aleph_1<\mathfrak c\), the present argument leaves open whether \(L\) fails to be canonical in any power strictly between \(\aleph_0\) and \(\mathfrak c\).

\section*{Acknowledgements}

OpenAI's GPT-5.6 Sol was used to assist with grammar, style, and exposition, and to revise portions of the proof text. All arguments and conclusions were checked by the author, who assumes full responsibility for the content of the manuscript.

\end{document}